\documentclass[12pt,reqno]{amsart}
\usepackage[utf8]{inputenc}
\usepackage{amsmath,amssymb,amsthm}
\usepackage{times}

\newcommand{\fl}{\longrightarrow}
\newcommand{\R}{\mathbb{R}}
\newcommand{\Hq}{\mathbb{H}}
\newcommand{\Sph}{\mathbb{S}}
\newcommand{\Img}{\operatorname{Im}\Hq}
\newcommand{\tr}{\operatorname{tr}}
\newcommand{\cof}{\operatorname{cof}}
\newcommand{\hess}{\operatorname{Hess}}
\newcommand{\dive}{\operatorname{div}}
\newcommand{\Id}{\mathrm{Id}}
\newcommand{\ip}[2]{\langle #1,#2\rangle}
\newcommand{\eps}{\varepsilon}
\newcommand{\Kp}{\mathcal K}

\numberwithin{equation}{section}

\theoremstyle{plain}
\newtheorem{lema}{Lemma}[section]
\newtheorem{pro}[lema]{Proposition}
\newtheorem{teo}[lema]{Theorem}
\newtheorem{corolario}[lema]{Corollary}
\newtheorem*{teoA}{Theorem A}
\theoremstyle{remark}
\newtheorem{remark}[lema]{Remark}

\begin{document}

\title[The Minkowski problem in $\Sph^3$]{The Minkowski problem in the three-sphere}

\author{Jos\'{e} A. G\'{a}lvez}
\address{Departamento de Geometr\'{i}a y Topolog\'{i}a, Instituto de Matem\'{a}ticas IMAG, Universidad de Granada}
\email{jagalvez@ugr.es}

\author{Yuanyuan Lian}
\address{Departamento de Geometr\'{i}a y Topolog\'{i}a, Instituto de Matem\'{a}ticas IMAG, Universidad de Granada}
\email{lianyuanyuan.hthk@gmail.com; yuanyuanlian@correo.ugr.es}

\author{Kai Zhang}
\address{Departamento de Geometr\'{i}a y Topolog\'{i}a, Instituto de Matem\'{a}ticas IMAG, Universidad de Granada}
\email{zhangkaizfz@gmail.com; zhangkai@ugr.es}

\thanks{This research has been partially supported by PID2024-160586NB-I00, PID2023-150727NB-I00.}



\date{}

\begin{abstract}
Let $\Sph^3$ be the unit sphere, viewed as the Lie group of unit quaternions with its standard metric. For an oriented surface $\Sigma\subset\Sph^3$ with unit normal $N$ we consider its left-invariant Gauss map $\eta(p)=p^{-1}N(p)\in\Sph^2$. We prove that, given $\Kp\in C^\infty(\Sph^2)$ with $\Kp>1$, there exists a strictly convex sphere in $\Sph^3$ whose Gauss curvature satisfies $K=\Kp\circ\eta$ if and only if $\int_{\Sph^2}v/\Kp(v)\,dA_{\Sph^2}=0$, and that such a sphere is unique up to left translations. The condition is the same as in the classical Minkowski problem in $\R^3$; in particular, it holds for every even function $\Kp$. Existence is obtained by the continuity method: openness relies on an infinitesimal rigidity result, proved by linearizing the index argument of G\'alvez and Mira, and the a priori estimates adapt to $\Sph^3$ the argument of Miranda and Nirenberg. Uniqueness follows from the uniqueness theorem for immersed spheres of G\'alvez and Mira.
\end{abstract}

\maketitle

\section{Introduction}

The classical Minkowski problem asks, given a positive function $f$ on $\Sph^2$, for a closed strictly convex surface in $\R^3$ whose Gauss curvature, as a function of the unit normal, is $f$. Since $dA_{\Sph^2}/f$ is the area element of the surface pulled back by the inverse of the Gauss map, the condition
$$
\int_{\Sph^2}\frac{v}{f(v)}\,dA_{\Sph^2}=0
$$
is necessary. Minkowski first solved the discrete version of the problem for convex polytopes, where the curvature is replaced by the areas of the faces \cite{Mi1}, and then obtained, by approximation, a generalized solution for arbitrary data, unique up to translations as a consequence of his inequality for mixed volumes \cite{Mi}. Alexandrov \cite{Ale} and Fenchel--Jessen \cite{FJ} extended this theory to arbitrary measures on $\Sph^2$.

The regularity of the solution, that is, whether smooth data produce a smooth surface, turned out to be much harder. Lewy \cite{Le} settled the case of analytic data, and Miranda \cite{Mir} introduced the continuity method together with an a priori estimate for the mean radius of curvature obtained from the maximum principle. Building on Miranda's ideas and on his own H\"older estimates for nonlinear elliptic equations in two variables \cite{Ni2}, Nirenberg \cite{Ni} gave the complete solution of the regular problem in $\R^3$; independently, Pogorelov \cite{Po1} proved the regularity of the generalized solution. In higher dimensions the problem was solved by Pogorelov \cite{Po2} and Cheng--Yau \cite{CY}. The Minkowski problem has since become a model for fully nonlinear elliptic equations in geometry. For instance, Guan and Guan \cite{GG} studied the analogous problem for the curvatures $\sigma_k$ ($1\leq k<n$), for which no explicit obstruction is known, and obtained existence by degree theory when $f$ is invariant under a group of isometries of $\Sph^n$ without fixed points, for example when $f$ is even.

Outside Euclidean space, the first question is which substitute of the Gauss map to use. In $\Sph^{n+1}$, Gerhardt \cite{Ge} regards the unit normal as a point of $\Sph^{n+1}$; in hyperbolic space, Espinar, G\'alvez and Mira \cite{EGM} use the hyperbolic Gauss map, and L.~Chen \cite{Ch}, following Guan and Guan, has solved the analogous problem for the horospherical Gauss map with even data. In a three-dimensional metric Lie group there is a natural substitute: the \emph{left-invariant Gauss map}, which sends each point of an oriented surface to the left translation to the identity of its unit normal. This map is a central tool in the theory of surfaces with constant or prescribed mean curvature in homogeneous spaces \cite{MP,MMPR,GM1,BGM,BR}; for example, it plays an essential role in the classification of constant mean curvature spheres in homogeneous three-manifolds \cite{MMPR}.

In this paper we study the analogue of the Minkowski problem in $\Sph^3$, viewed as the group of unit quaternions with its standard metric. If $\Sigma\subset\Sph^3$ is an oriented surface with unit normal $N$, its left-invariant Gauss map is
$$
\eta:\Sigma\fl\Sph^2\subset\Img,\qquad \eta(p)=\bar p\,N(p).
$$
Our main result is the following:

\begin{teoA}
Let $\Kp\in C^\infty(\Sph^2)$ with $\Kp>1$. There exists a strictly convex sphere $\Sigma\subset\Sph^3$, oriented by its outer normal, whose Gauss curvature satisfies $K=\Kp\circ\eta$ if and only if
$$
\int_{\Sph^2}\frac{v}{\Kp(v)}\,dA_{\Sph^2}=0 .
$$
In that case, $\Sigma$ is embedded, $\eta:\Sigma\to\Sph^2$ is a diffeomorphism, and $\Sigma$ is unique up to left translations among the immersed spheres satisfying $K=\Kp\circ\eta$ whose Weingarten endomorphism is negative definite.
\end{teoA}

Some comments on the statement:

\begin{itemize}
\item The hypothesis $\Kp>1$ is natural. Since $K=1+K_e$, the equation $K=\Kp\circ\eta$ is elliptic exactly when the surface is locally convex, that is, when $\Kp>1$. Moreover, if $\Kp<1$ there is no solution sphere (see Section~\ref{sec:prel}).

\item The integral condition is the same as in $\R^3$, although its origin is different: here it comes from a flux identity for the left-invariant Killing fields of $\Sph^3$ (Lemma~\ref{flujo}).

\item In particular, the problem has a solution for every even function $\Kp>1$. This contrasts with \cite{GG,Ch}, where evenness is used through an isometry of the ambient space acting as the antipodal map on the Gauss image. In $\Sph^3$ there is no such isometry: the isometries $p\mapsto a\,p\,b$ act on $\eta$ by the rotation $\eta\mapsto\bar b\,\eta\, b$, while the isometries $p\mapsto a\,\bar p\,b$ transform $\eta$ into the right-invariant Gauss map, up to sign and rotation. In our case, evenness only matters because it makes the obstruction vanish.

\item Since $K=1+K_e$, the theorem is equivalent to prescribing the extrinsic curvature: given $\Phi\in C^\infty(\Sph^2)$ with $\Phi>0$, there exists a strictly convex sphere with $K_e=\Phi\circ\eta$ if and only if $\int_{\Sph^2}v/(1+\Phi(v))\,dA_{\Sph^2}=0$.
\end{itemize}

The paper is organized as follows. In Section~\ref{sec:prel} we prove that the Jacobian of $\eta$ is the Gauss curvature, from which the necessity of the integral condition follows. Existence is obtained by the continuity method, deforming the constant function into $\Kp$. In Section~\ref{sec:jacobi} we compute the linearization of the equation and prove that its only solutions are those coming from left translations (Theorem~\ref{rigidez}); the proof is the linear version of the index argument of G\'alvez and Mira \cite{GM2}, which in turn generalizes that of Hopf and Alexandrov \cite{Ho,Al}, and it yields openness. For the a priori estimates, in Section~\ref{sec:dem} we adapt the argument of Miranda and Nirenberg \cite{Mir,Ni}: parametrizing the surface by its Gauss map, the endomorphism $C$ that plays the role of the radii of curvature satisfies inhomogeneous Codazzi equations, and the maximum principle applied to $\tr C=-2H/K$ bounds the principal curvatures. Finally, uniqueness follows from the uniqueness theorem for spheres of G\'alvez and Mira \cite{GM2}, since the left translations of a solution form a transitive family.

\section{Preliminaries}\label{sec:prel}

We identify the Euclidean space $\R^4$ with the quaternions
$$
\Hq=\{x_1+x_2{\bf i}+x_3{\bf j}+x_4{\bf k}:\ x_i\in\R\}.
$$
For $p=x_1+x_2{\bf i}+x_3{\bf j}+x_4{\bf k}$ we have $|p|^2=p\bar{p}$, where $\bar{p}=x_1-x_2{\bf i}-x_3{\bf j}-x_4{\bf k}$.

The unit sphere $\Sph^3$ is a Lie group, viewed as the set of unit quaternions,
$$
\Sph^3=\{p\in\Hq:\ p\bar{p}=1\},
$$
and $\bar{p}=p^{-1}$ for every $p\in\Sph^3$. The tangent space to $\Sph^3$ at $1$ is
$$
T_1\Sph^3=\Img=\{x_2{\bf i}+x_3{\bf j}+x_4{\bf k}:\ x_i\in\R\},
$$
which we identify with $\R^3$ via $x_2{\bf i}+x_3{\bf j}+x_4{\bf k}\equiv(x_2,x_3,x_4)$. With this identification,
$$
u\,v=-\langle u,v\rangle+u\times v,\qquad u, v\in\Img.
$$

Given $p_0\in\Sph^3$, the left translation $L_{p_0}(p)=p_0\,p$ and the right translation $R_{p_0}(p)=p\,p_0$ are isometries of the standard metric of $\Sph^3$. In particular, $T_{p_0}\Sph^3=p_0\,\Img=\Img \,p_0$.

Given an oriented surface $\Sigma$ in $\Sph^3$ with unit normal $N$, its left-invariant Gauss map $\eta:\Sigma\fl\Sph^2\subset\R^3\equiv\Img$ is defined by
$$
\eta(p)=\bar p\, N(p),\qquad p\in\Sigma.
$$
If $S_p=-dN_p$ denotes the Weingarten endomorphism associated with $N$, we define the endomorphism $A_p:T_{\eta(p)}\Sph^2\fl T_{\eta(p)}\Sph^2$ by
$$
A_p(w)=\bar p \, S_p(p\,w),\qquad p\in\Sigma,
$$
and the positive rotation of angle $\pi/2$, $J_\eta:T_{\eta}\Sph^2\fl T_{\eta}\Sph^2$,
$$J_\eta w=\eta\times w,\qquad \eta\in\Sph^2.$$
We will also use the right-invariant Gauss map $\eta_R:\Sigma\fl\Sph^2\subset\R^3\equiv\Img$, given by
$$
\eta_R(p)=N(p)\,\bar p ,\qquad p\in\Sigma.
$$
As usual, $K_e(p)=\det(S_p)$ denotes the extrinsic curvature of $\Sigma$ at $p$, $K(p)=1+K_e(p)$ its intrinsic or Gauss curvature, and $H(p)=\frac{1}{2}\tr (S_p)$ its mean curvature.

\begin{lema}\label{deta}
With the above notation,
\begin{equation*}
d\eta_p(pw)=J_{\eta}w-A_p(w),\qquad w\in T_{\eta(p)}\Sph^2 .
\end{equation*}
In particular, $\det (d\eta_p)=K(p)$ when $\Sigma$ is oriented by $N$ and $\Sph^2$ by its outer normal. Analogously, $\det (d(\eta_R)_p)=K(p)$.
\end{lema}

\begin{proof}
Let $v=pw\in T_p\Sigma$, then
$$
d\eta(v)=\bar v N+\bar p\,dN(v).
$$
 Since $\bar v=\bar w\bar p=-w\bar p$, we get
$
\bar vN=-w\eta=-w\times\eta=\eta\times w=J_\eta w,
$
because $w$ and $\eta$ are orthogonal. Moreover, $\bar p\,dN(v)=-\bar p S(pw)=-A(w)$. In a positively oriented orthonormal basis of $T_\eta\Sph^2$, $J_\eta=\left(\begin{smallmatrix}0&-1\\1&0\end{smallmatrix}\right)$ and $A$ is symmetric, so $\det(J_\eta-A)=1+\det A=1+\det S$, that is, $\det (d\eta_p)=1+K_e(p)=K(p)$.

The statement for $\eta_R$ is proved in the same way.
\end{proof}

An immediate consequence is that $\eta,\eta_R:\Sigma\to\Sph^2$ are local diffeomorphisms at $p$ if and only if $K(p)\neq 0$.

\begin{corolario}\label{cor:diffeo}
Let $\Sigma$ be an immersed sphere with $K>0$. Then $\eta,\eta_R:\Sigma\to\Sph^2$ are diffeomorphisms. If, moreover, $K>1$, then $\Sigma$ is strictly convex, embedded, and bounds a convex body contained in an open hemisphere of $\Sph^3$.
\end{corolario}

\begin{proof}
By Lemma~\ref{deta}, $\eta$ is a local diffeomorphism from a compact surface onto $\Sph^2$, hence a covering map; since $\Sph^2$ is simply connected, it is a diffeomorphism. The same holds for $\eta_R$.

If $K>1$, then $K_e>0$, and the sphere $\Sigma$ is strictly convex, embedded, and bounds a convex body contained in an open hemisphere of $\Sph^3$, by do Carmo--Warner \cite{dCW}.
\end{proof}

\begin{lema}\label{flujo}
Let $B$ be a domain in $\Sph^3$ whose boundary $\Sigma=\partial B$ is a compact embedded surface with outer normal $N$. Then
\[
\int_\Sigma \eta\,dA_\Sigma=0 .
\]
If, moreover, $K>0$, then $\displaystyle\int_{\Sph^2}\frac{v}{K(\eta^{-1}(v))}\,dA_{\Sph^2}=0$.
\end{lema}

\begin{proof}
Given $a\in\Img$, the vector field $V_a(p)=pa$ is a Killing field, so $\dive V_a=0$. Hence
$$0=\int_B\dive V_a=\int_\Sigma\ip{pa}{N}\,dA_\Sigma=\int_\Sigma\ip{a}{\eta}\,dA_\Sigma.$$
When $K>0$, $\eta:\Sigma\to\Sph^2$ is a diffeomorphism by Corollary~\ref{cor:diffeo}, and the second identity follows from the change of variables $v=\eta(p)$, whose Jacobian is $K$ by Lemma~\ref{deta}.
\end{proof}

\begin{corolario}
Let $\Kp:\Sph^2\to\R$ be a smooth positive function. If there exists an embedded sphere $\Sigma$ whose left-invariant Gauss map $\eta:\Sigma\to\Sph^2$ is a diffeomorphism and whose curvature is $K(p)=\Kp(\eta(p))$, then
$$
\int_{\Sph^2}\frac{v}{\Kp(v)}\,dA_{\Sph^2}=0.
$$
\end{corolario}

The prescribed curvature equation $K=\Kp\circ\eta$ is elliptic when $K_e=K-1>0$, which makes it natural to require $\Kp>1$. In fact, if $\Kp<1$ there is no sphere $\Sigma$ in $\Sph^3$ with $K=\Kp\circ\eta$: we would have $K_e<0$, so the second fundamental form would be Lorentzian at every point, and its two asymptotic line fields would contradict the Poincar\'e--Hopf theorem.

\section{Jacobi fields}\label{sec:jacobi}

Let $\Sigma_0$ be a smooth strictly convex sphere, oriented by its outer normal $N$, whose Gauss curvature satisfies $K(p)=\Kp(\eta(p))$, $p\in\Sigma_0$, for some $\Kp\in C^\infty(\Sph^2)$ with $\Kp>1$. Since $N$ is the outer normal, the second fundamental form of $\Sigma_0$ is negative definite or, equivalently, $g_S(u,v):=-\langle Su,v\rangle$ is a Riemannian metric on $\Sigma_0$. We denote by $\nabla$ and $\hess$ the gradient and the Hessian of the induced metric on $\Sigma_0$, and we use this metric to identify symmetric bilinear forms with self-adjoint endomorphisms; thus, $\hess\varphi$ will be regarded as either of them.

We fix $k\ge 2$ and $\alpha\in(0,1)$. For $\varphi\in C^{k+2,\alpha}(\Sigma_0)$ we consider the map $X^\varphi:\Sigma_0\to\Sph^3$ given by
\[
X^\varphi(p)=\exp_p\big(\varphi(p)N(p)\big),
\]
and we denote by $\Sigma_\varphi$ its image. There exists a neighborhood $\mathcal U$ of $0$ in $C^{k+2,\alpha}(\Sigma_0)$ such that, for $\varphi\in\mathcal U$, $X^\varphi$ is an immersion whose image is a strictly convex sphere. We denote by $N_\varphi$, $S_\varphi$, $K_\varphi$ and $\eta_\varphi$ its outer normal, Weingarten endomorphism, Gauss curvature and left-invariant Gauss map, regarded as functions on $\Sigma_0$, and we define the differentiable operator $\mathcal N_{\Kp}:\mathcal U\to C^{k,\alpha}(\Sigma_0)$ by
\[
\mathcal N_{\Kp}(\varphi)=\frac{1}{K_\varphi}-\frac{1}{\Kp\circ\eta_\varphi}.
\]
By hypothesis, $\mathcal N_{\Kp}(0)=0$.

Given $\varphi\in C^{k+2,\alpha}(\Sigma_0)$, for $|t|<\eps$ we consider the normal variation $X_t=X^{t\varphi}$ and we write $N_t$, $S_t$, $K_t$, $\eta_t$ instead of $N_{t\varphi}$, $S_{t\varphi}$, $K_{t\varphi}$, $\eta_{t\varphi}$. A dot denotes the derivative at $t=0$; for instance, $\dot N=\frac{d}{dt}\big|_{t=0}N_t$. The first variation formulas are the following:

\begin{lema}\label{firstvar}
With the above notation,
\[
\dot X=\varphi N,\qquad \dot N=-\nabla\varphi-\varphi\,p,\qquad \dot\eta=-\bar p\,\nabla\varphi,
\]
\[
\dot S=\hess \varphi+\varphi\,(S^2+\Id),\qquad \dot K=\ip{\cof S}{\hess \varphi}+2HK\,\varphi ,
\]
where $\ip{\cof S}{\hess\varphi}:=\tr\big(\!\cof S\circ\hess\varphi\big)$ and $\cof S=(\tr S)\Id-S$.
\end{lema}

\begin{proof}
The identity $\dot X=\varphi N$ is clear, and it gives
\begin{equation}
\label{arriba}
d\dot X(v)=v(\varphi)\,N+\varphi\,dN(v)=v(\varphi)\,N-\varphi\,Sv,\qquad v\in T_p\Sigma_0.
\end{equation}
Moreover, since $\ip{N_t}{X_t}=0$ and $\ip{N_t}{dX_t(v)}=0$, we get $\ip{\dot N}{p}=-\ip{N}{\dot X}=-\varphi$ and $\langle\dot N,v\rangle=-\langle N,d\dot X(v)\rangle=-v(\varphi)$. Since $\ip{\dot N}{N}=0$, we obtain the second identity.

Differentiating $\eta_t=\bar X_t\,N_t$ we get
$$
\dot\eta=\overline{\dot X}\,N+\bar p\,\dot N=\varphi\,\bar NN+\bar p(-\nabla\varphi-\varphi p)=-\bar p\,\nabla\varphi.
$$

For $\dot S$, we differentiate $dN_t=-dX_t\circ S_t$ at $t=0$ and evaluate at $v$; by \eqref{arriba},
\[
d\dot N(v)=-d\dot X(Sv)-\dot Sv=-(Sv)(\varphi)N+\varphi\, S^2v-\dot Sv.
\]
On the other hand, if $D$ is the Levi-Civita connection of $\R^4$, the Gauss formulas for $\Sigma_0\subset\Sph^3\subset\R^4$ give $D_v\nabla\varphi=\hess\varphi(v)+\ip{Sv}{\nabla\varphi}N-\ip{v}{\nabla\varphi}p$, so that by $\dot N=-\nabla\varphi-\varphi\,p$, 
\[
d\dot N(v)=-D_v\nabla\varphi-v(\varphi)\,p-\varphi\,v=-\hess\varphi(v)-\ip{Sv}{\nabla\varphi}N-\varphi\,v .
\]
Comparing the tangent parts we obtain $\dot Sv=\hess\varphi(v)+\varphi(S^2+\Id)v$.

Finally, since $K_t=1+\det S_t$, we have $\dot K=\tr(\cof S\circ\dot S)$. Moreover, since $\cof S\circ S^2=(\det S)S$ and $\tr\cof S=\tr S$, we get $\tr\big(\!\cof S\circ\varphi(S^2+\Id)\big)=\varphi(K_e+1)\tr S=2HK\varphi$.
\end{proof}

The linearized operator of the equation $K=\Kp\circ\eta$ at $\Sigma_0$ is
\[
\mathcal J\varphi:=\frac{d}{dt}\Big|_{t=0}\mathcal N_{\Kp}(t\varphi).
\]

\begin{lema}\label{J}
For every $\varphi\in C^{k+2,\alpha}(\Sigma_0)$,
\[
\mathcal J\varphi=-\frac{1}{K^{2}}\ip{\cof S}{\hess\varphi}+\Big\langle p\,\tilde\nabla\!\Big(\frac1\Kp\Big)(\eta)\,,\,\nabla\varphi\Big\rangle-\frac{2H}{K}\,\varphi ,
\]
where $\tilde\nabla$ denotes the gradient on $\Sph^2$, so that $p\,\tilde\nabla(1/\Kp)(\eta)\in T_p\Sigma_0$ is the translation by $p$ of the gradient of $1/\Kp$ at $\eta(p)$.

In particular, $\mathcal J$ is a linear second order elliptic operator with smooth coefficients, since $\cof S=(\det S)\,S^{-1}$ is negative definite.
\end{lema}

\begin{proof}
By Lemma~\ref{firstvar},
$$
\left.\frac{d}{dt}\right|_0\left(\frac{1}{K_t}\right)=-\frac{\dot K}{K^2}=-\frac{\ip{\cof S}{\hess\varphi}}{K^2}-\frac{2H\varphi}{K},
$$
and
\[
\left.\frac{d}{dt}\right|_0\left(\frac{1}{\Kp\circ\eta_t}\right)=\Big\langle\tilde\nabla\!\Big(\frac1\Kp\Big)(\eta),\dot\eta\Big\rangle=-\Big\langle\tilde\nabla\!\Big(\frac1\Kp\Big)(\eta),\bar p\nabla\varphi\Big\rangle=-\Big\langle p\,\tilde\nabla\!\Big(\frac1\Kp\Big)(\eta),\nabla\varphi\Big\rangle. \qedhere
\]
\end{proof}

The functions coming from left translations are solutions of $\mathcal J\varphi=0$:

\begin{lema}
For each $a\in\Img$, the function $Z_a:=\ip a{\eta_R}$ satisfies $\mathcal JZ_a=0$.
\end{lema}

\begin{proof}
Let $Y_s:\Sigma_0\to\Sph^3$, $Y_s(p)=e^{sa}p$. The map
\[
\Theta:\Sigma_0\times(-\delta,\delta)\to\Sph^3,\qquad \Theta(q,r)=\exp_q\big(rN(q)\big),
\]
is a diffeomorphism onto a tubular neighborhood $U$ of $\Sigma_0$ for $\delta>0$ small. For $|s|$ small, $Y_s(\Sigma_0)\subset U$ and $Y_s$ is $C^1$-close to the inclusion, so that
\[
\tau_s:=\pi_1\circ \Theta^{-1}\circ Y_s
\]
is a diffeomorphism of $\Sigma_0$, where $\pi_1$ is the projection onto $\Sigma_0$. Setting $\varphi_s:=\pi_2\circ \Theta^{-1}\circ Y_s\circ\tau_s^{-1}$, with $\pi_2$ the projection onto the second factor, we have
\[
Y_s=X^{\varphi_s}\circ\tau_s ,\qquad\text{that is,}\qquad e^{sa}\Sigma_0=\Sigma_{\varphi_s}.
\]
Moreover, $\varphi_s$ and $\tau_s$ depend smoothly on $s$, with $\varphi_0=0$ and $\tau_0=\Id$. Note that the identity $e^{sa}p=\exp_p(\varphi_s(p)N(p))$ does not hold pointwise, since the translation also moves points in tangent directions; the reparametrization $\tau_s$ absorbs this displacement.

Differentiating $Y_s(p)=X^{\varphi_s}(\tau_s(p))$ at $s=0$, and using that $X^{0}$ is the inclusion and that $\frac{d}{ds}\big|_{0}X^{\varphi_s}(q)=\dot\varphi_0(q)N(q)$, the variational field $V=ap$ of $Y_s$ is
\[
V=\dot\tau_0+\dot\varphi_0\,N ,
\]
with $\dot\tau_0$ tangent to $\Sigma_0$. Therefore
\[
\dot\varphi_0=\langle V,N\rangle=\langle ap,N\rangle=\langle a,N\bar p\rangle=Z_a .
\]
On the other hand, left translations preserve $\eta$ and $K$, so each $\Sigma_{\varphi_s}=e^{sa}\Sigma_0$ satisfies $K=\Kp\circ\eta$, that is, $\mathcal N_{\Kp}(\varphi_s)\equiv0$ for all $s$. Differentiating at $s=0$ by the chain rule,
\[
0=\frac{d}{ds}\Big|_{s=0}\mathcal N_{\Kp}(\varphi_s)=d\mathcal N_{\Kp}(0)[\dot\varphi_0]=\mathcal J Z_a .\qedhere
\]
\end{proof}

Our goal now is to prove the infinitesimal rigidity of the equation $K=\Kp\circ\eta$, that is, that every solution of $\mathcal J\varphi=0$ on $\Sigma_0$ is of the form $\varphi=Z_a$ for some $a\in\Img$. For this we adapt some ideas of \cite{GM2}.

\begin{lema}\label{transitiva}
For each $p\in\Sigma_0$, the linear map $\Phi_p:\Img\to\R\times T_p\Sigma_0$ given by
\[
\Phi_p(a)=\big(Z_a(p),\nabla Z_a(p)\big)
\]
is an isomorphism. In particular, the vector space $\mathcal Z:=\{Z_a:\ a\in\Img\}$ has dimension $3$.

Moreover, for each $\psi\in C^\infty(\Sigma_0)$ the map
$$p\mapsto a(p):=\Phi_p^{-1}\big(\psi(p),\nabla\psi(p)\big)\in\Img$$
is smooth, and it is the unique map such that the function $\psi-Z_{a(p)}$ vanishes at $p$ together with its differential.
\end{lema}

\begin{proof}
It suffices to prove that $\ker\Phi_p=\{0\}$. If $Z_a(p)=0$ and $\nabla Z_a(p)=0$, then
$$
\ip a{\eta_R(p)}=0\qquad\text{and}\qquad\ip a{d(\eta_R)_pv}=0\ \text{ for all }v\in T_p\Sigma_0.
$$
By Lemma~\ref{deta}, $d(\eta_R)_p:T_p\Sigma_0\to T_{\eta_R(p)}\Sph^2$ is an isomorphism, so $\langle a,w\rangle=0$ for all $w\in T_{\eta_R(p)}\Sph^2$. Hence $a\in\Img$ is orthogonal to $\eta_R(p)$ and to $T_{\eta_R(p)}\Sph^2$, that is, $a=0$.

The map $p\mapsto a(p)$ is obtained by inverting the isomorphism $\Phi_p$, which depends smoothly on $p$.
\end{proof}

\begin{teo}\label{rigidez}
Let $\psi\in C^\infty(\Sigma_0)$ be a solution of $\mathcal J\psi=0$. Then $\psi\in\mathcal Z$, that is, there exists $a\in\Img$ such that $\psi=\langle a,\eta_R\rangle$.
\end{teo}

\begin{proof}
The idea is to compare, at each point, the Jacobi field $\psi$ with the Jacobi field of the left translation that agrees with $\psi$ up to first order at that point.

Let $a(p)$ be the smooth map given by Lemma~\ref{transitiva}. For each $p\in\Sigma_0$ we consider
\[
\psi_p:=\psi-Z_{a(p)}\qquad \text{and}\qquad Q(p):=\hess\psi_p(p).
\]
Then $Q$ is a smooth field of symmetric bilinear forms on $\Sigma_0$.

Since $\psi_p$ and $\nabla\psi_p$ vanish at $p$ and $\mathcal J\psi_p=0$, Lemma~\ref{J} gives $\ip{\cof S(p)}{Q(p)}=0$. Let $\hat Q$ be the endomorphism of $T_p\Sigma_0$, self-adjoint with respect to $g_S$, given by $Q(v,w)=g_S(\hat Qv,w)$. Then $\hat Q=-S^{-1}Q$, and
$$
0=\ip{\cof S}{Q}=\ip{(\det S)S^{-1}}{Q}=K_e\,\tr\big(S^{-1}Q\big)=-K_e\tr\hat Q,
$$
so $\hat Q$ is traceless. Therefore, at each point of $\Sigma_0$, either both eigenvalues of $\hat Q$ vanish or they are opposite and nonzero. Away from the zeros of $Q$, the eigendirection of the positive eigenvalue defines a line field $\ell$ on $\Sigma_0$, and we will apply the Poincar\'e--Hopf theorem to it.

First, if $\psi_{p_0}$ vanished on an open set for some $p_0\in\Sigma_0$, then $\psi_{p_0}\equiv0$ by unique continuation \cite{Ar}, since $\psi_{p_0}$ is a solution of the elliptic equation $\mathcal J\varphi=0$. Hence $\psi=Z_{a(p_0)}$, as desired.

To finish the proof, we show that if no $\psi_p$ vanishes on an open set, then the singularities of $\ell$ are isolated and have negative index. This contradicts the Poincar\'e--Hopf theorem, since the sum of the indices must equal the Euler characteristic of $\Sigma_0$, which is $2$.

A point $p_0\in\Sigma_0$ is a singularity of $\ell$ if $Q(p_0)=0$. Then $\psi_{p_0}$ vanishes at $p_0$ up to order $2$. We take coordinates $(x_1,x_2)$ centered at $p_0$ such that $g_S(p_0)=dx_1^2+dx_2^2$, and we set $z=x_1+i x_2$. In these coordinates the principal part of $\mathcal J$ at $p_0$ is a positive multiple of the Euclidean Laplacian, since the coefficient matrix of $-\cof S/K^2$ is proportional to the inverse of $g_S$. The theorems of Hartman--Wintner and Bers \cite{HW,Be} on the local behavior of solutions of linear elliptic equations in two variables, applied to $\mathcal J\psi_{p_0}=0$, give $n\ge3$ and $c\in\mathbb C\setminus\{0\}$ such that
\[
\psi_{p_0}=\operatorname{Re}(c\,z^n)+o(|z|^n),\qquad \hess\psi_{p_0}=\hess\left(\operatorname{Re}(c\,z^n)\right)+o(|z|^{n-2}).
\]
For $p$ near $p_0$ we write
\[
Q(p)=\hess\big(\psi-Z_{a(p)}\big)(p)=\hess\big(\psi_{p_0}-Z_{b(p)}\big)(p)
=\hess\psi_{p_0}(p)-\hess Z_{b(p)}(p),
\]
with $b(p)=a(p)-a(p_0)$. By Lemma~\ref{transitiva}, $b(p)$ depends linearly on $\big(\psi_{p_0}(p),\nabla\psi_{p_0}(p)\big)$, which is $O(|z|^{n-1})$; hence $|b(p)|=O(|z|^{n-1})$. If $\{e_1,e_2,e_3\}$ is a fixed basis of $\Img$ and $b(p)=\sum_i b_i(p)e_i$, then $\hess Z_{b(p)}(p)=\sum_i b_i(p)\hess Z_{e_i}(p)=O(|z|^{n-1})$. Thus
\[
Q(z)=\hess(\operatorname{Re}(c\,z^n))+o(|z|^{n-2}).
\]
A classical computation (see, for example, \cite[Chapter VI]{Ho}) then shows that the zeros of $Q$, that is, the singularities of $\ell$, are isolated and have index $-\frac{n-2}{2}<0$.
\end{proof}

\section{Proof of Theorem A}\label{sec:dem}

The necessity of the integral condition was proved in Section~\ref{sec:prel}. Throughout this section we fix $\Kp\in C^\infty(\Sph^2)$ with $\Kp>1$ satisfying
\begin{equation}
\label{integrabilidad}
\int_{\Sph^2}\frac{v}{\Kp(v)}\,dA_{\Sph^2}=0,
\end{equation}
and we prove the existence and uniqueness, up to left translations, of a strictly convex sphere $\Sigma\subset\Sph^3$ satisfying $K=\Kp\circ\eta$.

\subsection{Existence}

For $\tau\in[0,1]$ we define $\Kp_\tau\in C^\infty(\Sph^2)$ by
\[
\frac{1}{\Kp_\tau}:=\frac{1-\tau}{c}+\frac{\tau}{\Kp},\qquad c:=\min\Kp>1.
\]
Then $\Kp_\tau$ also satisfies \eqref{integrabilidad}, $1<c\le\Kp_\tau\le\max\Kp$, and $\Kp_\tau\to\Kp_{\tau'}$ in $C^\infty$ as $\tau\to\tau'$. We use the continuity method, and define
\[
\mathcal T=\{\tau\in[0,1]:\ \text{there exists a strictly convex sphere satisfying } K=\Kp_\tau\circ\eta\}.
\]
For $\tau=0$, the totally umbilical sphere with curvature $c>1$ is a solution, so $\mathcal T\neq\emptyset$. It suffices to show that $\mathcal T$ is open and closed.

\subsubsection*{Step 1: Openness}

Let $\tau_0\in\mathcal T$ and let $\Sigma_0$ be a solution of $K=\Kp_{\tau_0}\circ\eta$, which is smooth by elliptic regularity. We use the notation of Section~\ref{sec:jacobi} with $\Kp=\Kp_{\tau_0}$.

By Lemma~\ref{transitiva}, $\mathcal Z$ has dimension $3$. Let $W\subset C^{k+2,\alpha}(\Sigma_0)$ be the $L^2$-orthogonal complement of $\mathcal Z$, and define $\mathcal N:(W\cap\mathcal U)\times\R^3\times[0,1]\to C^{k,\alpha}(\Sigma_0)$ by
\[
\mathcal N(\varphi,\lambda,\tau)=\frac{1}{K_\varphi}-\frac1{\Kp_\tau\circ\eta_\varphi}-\ip{\lambda}{\eta_{\varphi}} .
\]
Since $\Kp_\tau$ is smooth, $\mathcal N$ is of class $C^1$, and $\mathcal N(0,0,\tau_0)=0$. Let $\mathcal L$ be the partial differential of $\mathcal N$ with respect to $(\varphi,\lambda)$ at $(0,0,\tau_0)$. For a direction $(\psi,b)\in W\times\R^3$ we compute it along the line $t\mapsto(t\psi,tb,\tau_0)$:
\[
\mathcal N(t\psi,tb,\tau_0)=\frac1{K_{t\psi}}-\frac{1}{\Kp_{\tau_0}\circ\eta_{t\psi}}-t\,\langle b,\eta_{t\psi}\rangle .
\]
By definition of $\mathcal J$, the first two terms have derivative $\mathcal J\psi$ at $t=0$, so
\[
\mathcal L(\psi,b)=\mathcal J\psi-\langle b,\eta\rangle .
\]

By Lemma~\ref{J}, $\mathcal J$ is a second order elliptic operator with smooth coefficients on the compact surface $\Sigma_0$, hence a Fredholm operator of index $0$ from $C^{k+2,\alpha}(\Sigma_0)$ to $C^{k,\alpha}(\Sigma_0)$. Its restriction to $W$ has index $-3$, since $W$ has codimension $3$. Since $b\mapsto\langle b,\eta\rangle$ is defined on a space of dimension $3$, $\mathcal L:W\times\R^3\to C^{k,\alpha}(\Sigma_0)$ has index $0$.

We now show that $\mathcal L$ is injective. For $\varphi\in\mathcal U$, let
$$
\hat G_\varphi=\frac{1}{K_\varphi\circ\eta_\varphi^{-1}}\in C^{k,\alpha}(\Sph^2)
$$
be the inverse of the curvature of $\Sigma_\varphi$ seen on the unit sphere $\Sph^2$. Then $\frac{1}{K_{t\psi}}=\hat G_{t\psi}\circ\eta_{t\psi}$ and $\hat G_0=\frac{1}{\Kp_{\tau_0}}$. Since $\Sigma_\varphi$ is a strictly convex sphere, Lemma~\ref{flujo} gives
\begin{equation}\label{flujoG}
\int_{\Sph^2}v\,\hat G_\varphi(v)\,dA_{\Sph^2}=0\qquad\text{for all }\varphi\in\mathcal U .
\end{equation}

Let $(\psi,b)\in W\times\R^3$ with $\mathcal L(\psi,b)=0$, that is, $\mathcal J\psi=\langle b,\eta\rangle$. For $|t|$ small, $t\psi\in\mathcal U$, and we consider the function on $\Sph^2$
\[
h_t:=\hat G_{t\psi}-\frac{1}{\Kp_{\tau_0}},\qquad\text{so that}\qquad
\mathcal N(t\psi,0,\tau_0)=h_t\circ\eta_{t\psi}.
\]
Since $h_0\equiv0$, the chain rule gives
\[
\mathcal J\psi=\left.\frac{d}{dt}\right|_{t=0}\mathcal N(t\psi,0,\tau_0)
=\dot h_0\circ\eta+dh_0(\dot\eta)=\dot h_0\circ\eta,
\qquad \dot h_0=\left.\frac{d}{dt}\right|_{t=0}\hat G_{t\psi}.
\]
The hypothesis $\mathcal J\psi=\langle b,\eta\rangle$ then reads $\dot h_0\circ\eta=\langle b,\eta\rangle$ and, since $\eta$ is a diffeomorphism,
\[
\left.\frac{d}{dt}\right|_{t=0}\hat G_{t\psi}(v)=\langle b,v\rangle\qquad\text{for all }v\in\Sph^2 .
\]
Taking $\varphi=t\psi$ in \eqref{flujoG} and differentiating at $t=0$,
\[
0=\int_{\Sph^2}v\,\left.\frac{d}{dt}\right|_{t=0}\hat G_{t\psi}(v)\,dA_{\Sph^2}
=\int_{\Sph^2}v\,\langle b,v\rangle\,dA_{\Sph^2}=\frac{4\pi}{3}\,b .
\]
Hence $b=0$ and $\mathcal J\psi=0$. By elliptic regularity $\psi\in C^\infty(\Sigma_0)$ and, by Theorem~\ref{rigidez}, $\psi\in W\cap\mathcal{Z}=\{0\}$. Thus $\mathcal{L}$ is injective and, having index $0$, an isomorphism.

The implicit function theorem gives $\eps>0$ and a map $\tau\mapsto(\varphi(\tau),\lambda(\tau))$, defined for $|\tau-\tau_0|<\eps$, with $\mathcal N(\varphi(\tau),\lambda(\tau),\tau)=0$. This means that $\hat G_{\varphi(\tau)}(v)=\frac{1}{\Kp_\tau(v)}+\ip{\lambda(\tau)}{v}$ for $v\in\Sph^2$. Multiplying by $v$ and integrating over $\Sph^2$, by \eqref{flujoG} and \eqref{integrabilidad} for $\Kp_\tau$ we get
\[
0=\int_{\Sph^2}\frac{v}{\Kp_\tau(v)}\,dA_{\Sph^2}+\frac{4\pi}{3}\lambda(\tau)=\frac{4\pi}3\lambda(\tau).
\]
Thus $\lambda(\tau)=0$, and $\Sigma_{\varphi(\tau)}$ is a strictly convex sphere satisfying $K=\Kp_\tau\circ\eta$. Hence $\mathcal T$ is open.

\subsubsection*{Step 2: A priori estimates}

Following Miranda and Nirenberg \cite{Mir}, \cite[Section 16]{Ni}, we parametrize each solution by its Gauss map and apply the maximum principle to $-2H/K$, which will play the role of the sum of the principal radii of curvature.

Let $\tau\in[0,1]$ and let $\Sigma$ be a strictly convex sphere, oriented by its outer normal, with $K=\Kp_\tau\circ\eta$. Consider the function on $\Sph^2$
$$
f:=\frac{1}{\Kp_\tau}=\frac{1-\tau}{c}+\frac{\tau}{\Kp}.
$$
If $\delta:=\min\{1/\max\Kp,\,1-1/c\}>0$, then $\delta\le f\le1-\delta$, and the derivatives of $f$ of any order are bounded independently of $\tau$.

In this step $g$, $\nabla$, $\hess$ and $\Delta$ denote the standard metric of $\Sph^2$, its Levi-Civita connection, its Hessian and its Laplacian, $\omega$ is the area form of $\Sph^2$, and $J_v w=v\times w$ is the rotation of angle $\pi/2$ on $T_v\Sph^2$; recall that $\nabla J=0$. On tensor fields, $\Delta$ is the connection Laplacian $\Delta\Phi=\tr_g\nabla^2\Phi$, where $\nabla^2_{\xi,\zeta}\Phi=\nabla_\xi\nabla_\zeta\Phi-\nabla_{\nabla_\xi\zeta}\Phi$.

By Corollary~\ref{cor:diffeo}, $\eta:\Sigma\to\Sph^2$ is a diffeomorphism, and we consider the parametrization $X:=\eta^{-1}:\Sph^2\to\Sigma\subset\Sph^3$. Given $v\in\Sph^2$, we define the endomorphism $B$ of $T_v\Sph^2$ by
$$
Bw:=\bar X(v)\,dX_v(w),\qquad w\in T_v\Sph^2 .
$$
The symmetric part of $B$ plays a role similar to that of the matrix of the radii of curvature in the Minkowski problem in $\R^3$.

\begin{lema}\label{radios}
With the above notation, $B=C-fJ$, where $C$ is a self-adjoint endomorphism of $T\Sph^2$ such that:
\begin{enumerate}
\item $C=-f\cof A$, where $A=A_{X(v)}$. In particular, $C$ is positive definite and $\tr C=-\dfrac{2H}{K}\circ X$.
\item $\det C=f(1-f)$.
\item Codazzi equations: $(\nabla_{w_1} C)w_2-(\nabla_{w_2} C)w_1=-\omega(w_1,w_2)\,\nabla f$ for all $w_1,w_2\in T_v\Sph^2$.
\end{enumerate}
\end{lema}

\begin{proof}
Let $p=X(v)$, so that $\eta(p)=v$ and $dX(w)=p\,Bw$. Differentiating $\eta\circ X=\Id$ and using Lemma~\ref{deta} we get $(J-A)B=\Id$. For any invertible endomorphism $M$ of a vector plane, $M^{-1}=\frac{1}{\det M}\big((\tr M)\Id-M\big)$. Since $\tr J=0$ and $\det(J-A)=K=1/f$, we obtain
$$
B=(J-A)^{-1}=f\big(-(\tr A)\Id-J+A\big)=-f\cof A-fJ .
$$
Thus $C=-f\cof A$ is self-adjoint. Since $A$ is negative definite and $\det A=K_e>0$, the endomorphism $\cof A=(\det A)A^{-1}$ is negative definite, so $C$ is positive definite. Moreover, $\tr C=-f\tr A=-2H/K$ and $\det C=f^2\det(\cof A)=f^2K_e=f^2(1/f-1)=f(1-f)$.

For the Codazzi equations we use the Maurer--Cartan equation of $\theta=\bar X\,dX$. Since $d\bar X=-\bar X\,dX\,\bar X$, we have $d\theta+\theta\wedge\theta=0$, where $(\theta\wedge\theta)(w_1,w_2)=Bw_1\,Bw_2-Bw_2\,Bw_1=2\,Bw_1\times Bw_2$ is proportional to $v$. If $D$ is the Levi-Civita connection of $\R^3$, for vector fields $Y$ tangent to $\Sph^2$ we have $D_{w_1} Y=\nabla_{w_1} Y-\ip{w_1}{Y}v$, so the tangent component of $d\theta(w_1,w_2)$ is $(\nabla_{w_1} B)w_2-(\nabla_{w_2} B)w_1$. Therefore $(\nabla_{w_1} B)w_2=(\nabla_{w_2} B)w_1$ and, since $\nabla J=0$,
$$
(\nabla_{w_1} C)w_2-(\nabla_{w_2} C)w_1=w_1(f)\,Jw_2-w_2(f)\,Jw_1=-\omega(w_1,w_2)\,\nabla f,
$$
where the last identity is checked in a positive orthonormal basis $\{e_1,e_2\}$ with $Je_1=e_2$.
\end{proof}

As in \cite[Section 16]{Ni}, the key to the estimate is an identity for the second derivatives of $C$ obtained from the Codazzi equations. To derive it we use conformal coordinates on $\Sph^2$. Let $z=x+iy$ be a positively oriented local conformal coordinate on $\Sph^2$, with
$$
g=\lambda^2|dz|^2,\qquad \lambda>0,\qquad \partial_z=\tfrac12(\partial_x-i\,\partial_y),\quad \partial_{\bar z}=\tfrac12(\partial_x+i\,\partial_y).
$$
We extend $g$, $C$ and the other tensors complex-bilinearly. Then $g(\partial_z,\partial_z)=0$, $g(\partial_z,\partial_{\bar z})=\lambda^2/2$, $J\partial_z=i\,\partial_z$, $\omega(\partial_{\bar z},\partial_z)=-\frac{i}{2}\lambda^2$, and the only nonzero Christoffel symbols are
\begin{equation}\label{christoffel}
\nabla_{\partial_z}\partial_z=\frac{2\lambda_z}{\lambda}\,\partial_z,\qquad \nabla_{\partial_{\bar z}}\partial_{\bar z}=\frac{2\lambda_{\bar z}}{\lambda}\,\partial_{\bar z}.
\end{equation}
Since $g$ has curvature $1$, we have $-4(\log\lambda)_{z\bar z}=\lambda^2$. Moreover, by \eqref{christoffel}, the connection Laplacian of a tensor $\Phi$ is $\Delta\Phi=\frac{2}{\lambda^2}\big(\nabla_{\partial_z}\nabla_{\partial_{\bar z}}\Phi+\nabla_{\partial_{\bar z}}\nabla_{\partial_z}\Phi\big)$, and the Hessian of a function $\varphi$ satisfies
\begin{equation}\label{hessconforme}
\hess\varphi(\partial_z,\partial_z)=\varphi_{zz}-\frac{2\lambda_z}{\lambda}\varphi_z=\lambda^2\big(\lambda^{-2}\varphi_z\big)_z .
\end{equation}

We denote $T=\tr C$ and $Q=\ip{C\partial_z}{\partial_z}$, the $(2,0)$-part of $C$, so that
$$
\ip{C\,\cdot}{\cdot}=Q\,dz^2+\frac{T}{2}\,g+\bar Q\,d\bar z^2.
$$
A self-adjoint endomorphism of $T\Sph^2$ is determined by its trace and its $(2,0)$-part.

Taking $w_1=\partial_{\bar z}$, $w_2=\partial_z$ in the Codazzi equations of Lemma~\ref{radios} and taking the inner product with $\partial_z$, we get
$$
(\nabla_{\partial_{\bar z}}C)(\partial_z,\partial_z)-(\nabla_{\partial_z}C)(\partial_{\bar z},\partial_z)=-\omega(\partial_{\bar z},\partial_z)\,f_z=\frac{i}{2}\lambda^2f_z,
$$
where we write $C$ also for the bilinear form $\ip{C\,\cdot}{\cdot}$. By \eqref{christoffel},
$$
(\nabla_{\partial_{\bar z}}C)(\partial_z,\partial_z)=Q_{\bar z}\quad\text{and}\quad
(\nabla_{\partial_z}C)(\partial_{\bar z},\partial_z)=\Big(\frac{\lambda^2T}{4}\Big)_z-\frac{2\lambda_z}{\lambda}\,\frac{\lambda^2T}{4}=\frac{\lambda^2}{4}\,T_z ,
$$
which gives
\begin{equation}\label{codazzi}
Q_{\bar z}=\frac{\lambda^2}{4}\big(T_z+2i\,f_z\big).
\end{equation}

\begin{lema}\label{laplacianoC}
The connection Laplacian of $C$ satisfies
$$
\Delta C=\hess T+2C-T\,\Id+E,\qquad\text{where}\quad E=-2J\circ\hess^0 f
$$
and $\hess^0f=\hess f-\frac12(\Delta f)\Id$ is the traceless part of $\hess f$. In particular, $E$ is self-adjoint and traceless, and $\|E\|\le2\|\hess f\|$.
\end{lema}

\begin{proof}
Both sides are self-adjoint endomorphisms, so it suffices to compare their traces and their $(2,0)$-parts in a conformal coordinate $z$.

Since $\nabla g=0$, the trace commutes with $\Delta$, and $\tr\Delta C=\Delta T$. On the other hand, $E$ is traceless, because $J$ anticommutes with traceless self-adjoint endomorphisms, so
$$\tr(\hess T+2C-T\,\Id+E)=\Delta T+2T-2T=\Delta T.$$

For the $(2,0)$-part, since $g(\partial_z,\partial_z)=0$ and by \eqref{christoffel}, only $(2,0)$-components appear, and we get
$$
\big(\nabla_{\partial_z}\nabla_{\partial_{\bar z}}C\big)(\partial_z,\partial_z)=\lambda^4\big(\lambda^{-4}Q_{\bar z}\big)_z,\qquad
\big(\nabla_{\partial_{\bar z}}\nabla_{\partial_z}C\big)(\partial_z,\partial_z)=\Big(\lambda^4\big(\lambda^{-4}Q\big)_z\Big)_{\bar z}.
$$
Expanding, the second expression minus the first one equals $-4(\log\lambda)_{z\bar z}\,Q=\lambda^2Q$. By \eqref{codazzi} and \eqref{hessconforme},
$$
\lambda^4\big(\lambda^{-4}Q_{\bar z}\big)_z=\frac{\lambda^2}{4}\,\lambda^2\big(\lambda^{-2}(T_z+2if_z)\big)_z=\frac{\lambda^2}{4}\Big(\hess T(\partial_z,\partial_z)+2i\,\hess f(\partial_z,\partial_z)\Big).
$$
Hence
$$
\ip{\Delta C\,\partial_z}{\partial_z}=\frac{2}{\lambda^2}\Big(2\,\lambda^4\big(\lambda^{-4}Q_{\bar z}\big)_z+\lambda^2Q\Big)=\hess T(\partial_z,\partial_z)+2Q+2i\,\hess f(\partial_z,\partial_z).
$$
On the other hand, the $(2,0)$-part of $\hess T+2C-T\,\Id$ is $\hess T(\partial_z,\partial_z)+2Q$ and, since $J\partial_z=i\,\partial_z$, the $(2,0)$-part of $E$ is $\ip{-2J\hess^0f\,\partial_z}{\partial_z}=2i\,\hess f(\partial_z,\partial_z)$. This proves the identity. The bound for $\|E\|$ holds because $J$ is an isometry and $\|\hess^0f\|\le\|\hess f\|$.
\end{proof}

If $f$ is constant, Lemma~\ref{laplacianoC} is the classical identity for the matrix of the radii of curvature in the Minkowski problem in $\R^3$. The term $E$ appears because, in $\Sph^3$, the Codazzi equations \eqref{codazzi} are inhomogeneous.

\begin{pro}
Let $d=f(1-f)$, with minimum $d_{\min}$ and maximum $d_{\max}$, and set $E_0=2\max_{\Sph^2}\|\hess f\|$, $L_0=\max_{\Sph^2}|\Delta\log d|$ and
$$
M=\frac{E_0+\sqrt{E_0^2+4d_{\max}(4+L_0)}}{2}.
$$
Then $-2H/K\le M$ and the eigenvalues of $C$ lie in the interval $[d_{\min}/M,\,M]$. In particular, the principal curvatures $\kappa_1,\kappa_2$ of $\Sigma$ satisfy
$$
\frac{d_{\min}}{(1-\delta)M}\le|\kappa_i|\le\frac{M}{\delta},\qquad i=1,2.
$$
\end{pro}

\begin{proof}
Let $p_0$ be a point where $T=\tr C=-2H/K$ attains its maximum, and let $z=x+iy$ be a conformal coordinate on $\Sph^2$ centered at $p_0$ with $g=\lambda^2|dz|^2$, $\lambda(p_0)=1$ and $d\lambda(p_0)=0$; for instance, twice the stereographic projection from $-p_0$, for which $\lambda=(1+|z|^2/4)^{-1}$.

At $p_0$ the vector fields $\partial_x,\partial_y$ are orthonormal and, by \eqref{christoffel}, $\nabla\partial_x=\nabla\partial_y=0$. Differentiating $\log\det C=\log d$ and using $\nabla_\xi(C^{-1})=-C^{-1}(\nabla_\xi C)\,C^{-1}$, we obtain at $p_0$
$$
\Delta\log d=\tr\big(C^{-1}\Delta C\big)-\tr\big(C^{-1}(\nabla_{\partial_x}C)\,C^{-1}(\nabla_{\partial_x}C)\big)-\tr\big(C^{-1}(\nabla_{\partial_y}C)\,C^{-1}(\nabla_{\partial_y}C)\big).
$$
The last two terms are nonpositive: since $\nabla_{\partial_x}C$ is self-adjoint, $\tr\big(C^{-1}(\nabla_{\partial_x}C)\,C^{-1}(\nabla_{\partial_x}C)\big)=\tr(P^2)\ge0$ with $P=C^{-1/2}(\nabla_{\partial_x}C)\,C^{-1/2}$ self-adjoint, and the same holds for $\partial_y$.

Since $T$ attains its maximum at $p_0$, we have $\hess T\le0$ there and, since $C^{-1}$ is positive definite, $\tr(C^{-1}\hess T)\le0$. Thus, by Lemma~\ref{laplacianoC}, at $p_0$
$$
\Delta\log d\le 4-T\,\tr(C^{-1})+\tr(C^{-1}E).
$$
Since $\tr(C^{-1})=T/\det C=T/d$ and $E\le E_0\Id$, we also have $\tr(C^{-1}E)\le E_0\,T/d$. Therefore, at $p_0$,
$$
T^2\le E_0\,T+d\,(4-\Delta\log d)\le E_0\,T+d_{\max}(4+L_0),
$$
which gives $T\le M$ on $\Sph^2$.

Since the eigenvalues of $C$ are positive, each of them is bounded by $T\le M$ and, since their product is $d\ge d_{\min}$, each of them is at least $d_{\min}/M$.

Finally, by Lemma~\ref{radios}, $A=-\frac1f\cof C$, whose eigenvalues are $-\lambda_2/f$ and $-\lambda_1/f$ if $\lambda_1,\lambda_2$ are the eigenvalues of $C$. Since $A$ and $S$ are conjugate and $\delta\le f\le1-\delta$, we obtain the bounds for the principal curvatures.
\end{proof}

Since $\delta\le f\le 1-\delta$ and the derivatives of $f$ are bounded independently of $\tau$, the constants $d_{\max}$, $E_0$, $L_0$ and $M$ are bounded above, and $d_{\min}$ is bounded below by a positive constant, independently of $\tau$. Hence there exists a constant $\kappa_0>0$, depending only on $\Kp$, such that the principal curvatures of any solution $\Sigma$ of $K=\Kp_\tau\circ\eta$, $\tau\in[0,1]$, satisfy
\begin{equation}\label{cotacurvaturas}
\kappa_0\le|\kappa_i|\le\frac1{\kappa_0},\qquad i=1,2.
\end{equation}

\subsubsection*{Step 3: Closedness}

We now show that $\mathcal T$ is closed. As in \cite[Section 17]{Ni}, we combine the curvature estimates of Step~2 with Nirenberg's  theorem on the H\"older continuity of the second derivatives of solutions of nonlinear elliptic equations in two variables \cite{Ni2} (see also \cite[Chapter 17]{GT}).

Let $\tau_n\in\mathcal T$ with $\tau_n\to\tau_*$, and let $\Sigma_n$ be a strictly convex sphere, oriented by its outer normal, with $K=\Kp_{\tau_n}\circ\eta$.

\emph{$C^{2,\alpha}$ estimates.} Given $p\in\Sigma_n$, let $\{E_1,E_2\}$ be an orthonormal basis of $T_p\Sigma_n$ and $N=N_n(p)$, so that $\{p,E_1,E_2,N\}$ is an orthonormal basis of $\R^4$. We consider the totally geodesic  projection centered at $p$,
$$
G_p:\{q\in\Sph^3:\ \ip{q}{p}>0\}\fl\R^3,\qquad G_p(q)=\frac{\big(\ip{q}{E_1},\ip{q}{E_2},\ip{q}{N}\big)}{\ip{q}{p}},
$$
a diffeomorphism with $G_p(p)=0$ that maps $E_1,E_2,N$ to the standard basis of $\R^3$. Since $G_p$ maps great circles onto straight lines, the Levi-Civita connections of $\Sph^3$ and $\R^3$ are projectively equivalent, that is, $\hat\nabla_\xi\zeta=\nabla_\xi\zeta+\rho(\xi)\zeta+\rho(\zeta)\xi$ for some $1$-form $\rho$. Hence, for a surface, the second fundamental forms in $\Sph^3$ and in $\R^3$ (computed with respect to a common conormal $1$-form) coincide up to a positive factor that depends smoothly only on the point and on the tangent plane.

By \eqref{cotacurvaturas}, there exists $r_0>0$, independent of $n$ and $p$, such that a neighborhood $U_p$ of $p$ in $\Sigma_n$ is mapped by $G_p$ onto the graph $\{x_3=u(x_1,x_2)\}$ of a function $u$ defined on the disk of radius $r_0$, with $u(0)=0$, $Du(0)=0$ and $|u|_{C^2}$ bounded independently of $n$ and $p$. By the previous paragraph, and since the left-invariant Gauss map of $U_p$ at $G_p^{-1}(x,u(x))$ is a smooth function of $(x,u,Du)$, the equation $K_e=K-1=\Kp_{\tau_n}\circ\eta-1$ can be written as the Monge--Amp\`ere equation
$$
\det D^2u=\Psi_n(x,u,Du),
$$
where $\Psi_n$ is a smooth positive function, depending smoothly on $\tau_n$, whose derivatives are bounded uniformly in $n$.

Since $D^2u$ is bounded and, by \eqref{cotacurvaturas}, $\det D^2u$ is bounded below by a positive constant, the equation is uniformly elliptic along the solutions. Nirenberg's theorem \cite{Ni2} then gives a bound for $u$ in $C^{2,\alpha}$ on the disk of radius $r_0/2$, for some $\alpha\in(0,1)$ independent of $n$ and $p$.

\emph{Passing to the limit.} By the Arzel\`a--Ascoli theorem, every sequence of such graphs has a subsequence converging in $C^{2,\beta}$ for $\beta\in(0,\alpha)$. Since $\Sph^3$ is compact and the graphs are defined on disks of uniform radius, a bounded number of them covers each $\Sigma_n$, and a standard diagonal argument shows that, after passing to a subsequence, $\Sigma_n$ converges in $C^{2,\beta}$ to a compact immersed surface $\Sigma_*$ of class $C^{2,\beta}$. Moreover, for $n$ large enough, $\Sigma_n$ is a normal graph over $\Sigma_*$, so $\Sigma_*$ is a sphere.

The $C^{2,\beta}$ convergence implies that the outer normals $N_n$, the left-invariant Gauss maps $\eta_n$ and the Gauss curvatures $K_n$ converge uniformly to those of $\Sigma_*$. Hence $\Sigma_*$ satisfies $K=\Kp_{\tau_*}\circ\eta$. Moreover, the bounds \eqref{cotacurvaturas} pass to the limit, and the Weingarten endomorphism of $\Sigma_*$ with respect to the limit $N_*$ of the outer normals is negative definite. By Corollary~\ref{cor:diffeo}, $\Sigma_*$ is a strictly convex embedded sphere, and $N_*$ is its outer normal.

Finally, the equation $\det D^2u=\Psi_{*}(x,u,Du)$ satisfied by the local graphs of $\Sigma_*$ is uniformly elliptic with smooth right-hand side, so $\Sigma_*$ is smooth by elliptic regularity. Thus $\tau_*\in\mathcal T$, and $\mathcal T$ is closed.

\medskip

Since $\mathcal T\subset[0,1]$ is nonempty, open and closed, $\mathcal T=[0,1]$. For $\tau=1$ we obtain a strictly convex embedded sphere, oriented by its outer normal, satisfying $K=\Kp\circ\eta$, which proves the existence part of Theorem~A.

\subsection{Uniqueness}

For uniqueness we use the general uniqueness theorem for spheres in \cite{GM2}, which we now recall. Let $M$ be a $3$-manifold and $G^2(M)$ the bundle of oriented tangent $2$-planes of $M$. A family $\mathcal S$ of oriented immersed surfaces in $M$ is \emph{transitive} \cite[Def.~2.1]{GM2} if:
\begin{enumerate}
\item each $\Gamma\in\mathcal S$ lifts to an embedding $\mathcal L_\Gamma$ into $G^2(M)$;
\item for each $(p,\Pi)\in G^2(M)$ there exists a unique $\Gamma=\Gamma(p,\Pi)\in\mathcal S$ with $(p,\Pi)\in\mathcal L_\Gamma$;
\item $\Gamma(p,\Pi)$ depends in a $C^3$ way on $(p,\Pi)$.
\end{enumerate}
A class $\mathcal A$ of oriented immersed surfaces is \emph{modeled by an elliptic PDE} \cite[Def.~2.3]{GM2} if its elements are exactly the solutions of a family of absolutely elliptic PDEs when the surfaces are written locally as graphs over their tangent planes.

\begin{teo}[{\cite[Thm.~2.4]{GM2}}]\label{GM}
If $\mathcal A$ is modeled by an elliptic PDE and there exists a transitive family $\mathcal S\subset\mathcal A$, then every immersed sphere in $\mathcal A$ belongs to $\mathcal S$.
\end{teo}

Let $\Sigma_0$ be the strictly convex sphere satisfying $K=\Kp\circ\eta$ obtained in the previous subsection.

\begin{teo}\label{unicidad}
Every immersed sphere in $\Sph^3$ satisfying $K=\Kp\circ\eta$ whose Weingarten endomorphism is negative definite is a left translation of $\Sigma_0$.
\end{teo}

\begin{proof}
Let $\mathcal A$ be the class of oriented immersed surfaces in $\Sph^3$ with negative definite Weingarten endomorphism and $K=\Kp\circ\eta$, that is, $\det S=\Kp(\eta)-1$ with $S$ negative definite. Written locally as a graph over its oriented tangent plane, this condition is a Monge--Amp\`ere type equation, which is elliptic on the branch where $S$ is negative definite because $\Kp-1>0$; moreover, the dependence on $\eta$ is of first order. Thus $\mathcal A$ is modeled by an elliptic PDE in the sense of \cite[Def.~2.3]{GM2}.

Let $\mathcal S=\{q\,\Sigma_0:\ q\in\Sph^3\}$. By Corollary~\ref{cor:diffeo}, $\eta:\Sigma_0\to\Sph^2$ is a diffeomorphism, and by \cite[Example~2.2]{GM2} the family $\mathcal S$ is transitive. Explicitly, given $(p,N)$ with $N\in T_p\Sph^3$ unitary, the unique left translation of $\Sigma_0$ passing through $p$ with normal $N$ is $q\,\Sigma_0$ with $q=p\,x^{-1}$, where $x=\eta^{-1}(\bar pN)\in\Sigma_0$. Since left translations preserve $\eta$, $K$ and the sign of $S$, we have $\mathcal S\subset\mathcal A$, and Theorem~\ref{GM} concludes the proof.
\end{proof}

\begin{remark}
If a convex sphere is oriented by its inner normal, its Weingarten endomorphism is positive definite and its left-invariant Gauss map is $-\eta$. The solutions of $K=\Kp\circ\eta$ with this orientation are therefore the solutions, oriented by the outer normal, of the problem with datum $\tilde\Kp(v)=\Kp(-v)$, which also satisfies \eqref{integrabilidad}. This is why the uniqueness in Theorem~\ref{unicidad} is stated within the branch where $S$ is negative definite.
\end{remark}

Finally, we would like to point out that we are currently investigating the Minkowski problem in the general setting in which the ambient space is a metric Lie group $G$, that is, a Lie group endowed with a left-invariant metric. The left-invariant Gauss map is still defined in this setting, with values in the unit sphere of the Lie algebra, and it is preserved by left translations, which are isometries of $G$; hence the problem of prescribing the curvature of a sphere as a function of its left-invariant Gauss map makes sense. However, several ingredients of the present argument rely on the bi-invariance of the metric of $\mathbb{S}^3$. Since the sectional curvature of $G$ is not constant, the natural quantity to prescribe is the extrinsic curvature rather than the Gauss curvature. Moreover, the Jacobian of $\eta$ is no longer determined by the curvature of the surface, and the left-invariant vector fields of $G$ are not Killing in general, which affects both the form of the obstruction and the parametrization by the Gauss map used in Section~4. When $G$ is not compact, the a priori estimates must also prevent the solutions from escaping to infinity.

~\\
\noindent\textbf{AI usage declaration.} The construction of the self-adjoint endomorphism $C$ in Section 4 was suggested to us by ChatGPT. The paper contains no AI writing, and the authors assume responsibility for its correctedness.

\end{document}